\documentclass[11pt,a4paper]{article}
\usepackage[T1]{fontenc}
\usepackage[utf8]{inputenc}
\usepackage{lmodern}
\usepackage[a4paper,left=28mm,right=28mm,top=25mm,bottom=26mm,headheight=14pt]{geometry}
\usepackage{amsmath,amssymb,amsthm,mathtools}
\usepackage{microtype,enumitem,fancyhdr,xcolor}
\usepackage[unicode,hidelinks]{hyperref}
\definecolor{ink}{RGB}{30,48,63}
\setlist[enumerate]{leftmargin=*,itemsep=4pt,topsep=5pt}
\numberwithin{equation}{section}
\newtheorem{theorem}{Theorem}[section]
\newtheorem{lemma}[theorem]{Lemma}
\newtheorem{corollary}[theorem]{Corollary}
\theoremstyle{definition}
\newtheorem{definition}[theorem]{Definition}
\newcommand{\R}{\mathbb R}
\newcommand{\dd}{\,\mathrm d}
\DeclareMathOperator{\supp}{supp}
\DeclareMathOperator{\dist}{dist}
\newcommand{\norm}[1]{\left\lVert #1\right\rVert}
 
\title{\textcolor{ink}{Fractional caloric capacities: equality and subadditivity}}
\author{Àlex Martín-Agüera and
  \texorpdfstring{\href{https://orcid.org/0000-0001-7616-6865}{Laura Prat}}{Laura Prat}
  \thanks{Departament de Matemàtiques, Universitat Autònoma de Barcelona,
    08193 Bellaterra, Barcelona, Spain. E-mail:
    \href{mailto:alex.martin@uab.cat}{\texttt{alex.martin@uab.cat}},
    \href{mailto:laura.prat@uab.cat}{\texttt{laura.prat@uab.cat}}.}}
\date{}
 
\makeatletter
\renewcommand{\@maketitle}{
  \newpage\null\vskip0.4em
  \begin{center}
    {\LARGE\@title\par}
    \vskip0.5em
    {\large\begin{tabular}[t]{c}\@author\end{tabular}\par}
  \end{center}
  \vskip0.5em}
\makeatother
\begin{document}
\maketitle
 
\begin{abstract}
For $0<\alpha\le1$, we study the capacities associated with the fractional
heat operator $\partial_t+(-\Delta_x)^\alpha$ and its adjoint, including the
classical heat operator at the endpoint $\alpha=1$. We prove that the
distributional capacities of the operator and of its adjoint coincide, and
that both agree with their positive-measure counterparts. In particular,
removable sets for bounded solutions of the $1/2$-fractional heat equation
are characterized by a capacity defined in terms of positive measures only.
As a consequence, the fractional caloric and thermal capacities are
countably subadditive with constant one.
\end{abstract}

\section{Introduction}\label{sec:intro}
 
Mateu and Prat \cite{MP} introduced the $1/2$-fractional caloric
capacity to characterize removable sets for bounded solutions of the
$1/2$-fractional heat equation. Fix a compact set
$E \subset \R^{n+1}$ and write $\overline{x} = (x, t)$ with
$x \in \R^n$ and $t \in \R$. The capacity of $E$ is
\begin{equation}\label{eq:capacity}
  \gamma_{1/2}(E) = \sup \lvert \langle T, 1 \rangle \rvert,
\end{equation}
where the supremum is taken over all distributions $T$ supported in $E$
with $\lVert K_{1/2} * T \rVert_\infty \leq 1$. Here $K_{1/2}$ is the
fundamental solution of the $1/2$-fractional heat equation
\[
  \Theta^{1/2} u := \partial_t u + (-\Delta_x)^{1/2} u = 0,
\]
which vanishes for $t \leq 0$. Explicitly, with
$c_n = \Gamma((n+1)/2)/\pi^{(n+1)/2}$,
\begin{equation}\label{eq:K}
  K_{1/2}(x,t) = \begin{cases}
    \dfrac{c_n\,t}{(t^2 + \lvert x \rvert^2)^{(n+1)/2}} & t > 0 \\[6pt]
    0 & t \leq 0
  \end{cases}.
\end{equation}
 
Restricting the supremum in \eqref{eq:capacity} to positive Radon
measures gives the positive capacity $\gamma_{1/2,+}(E)$. Since $K_{1/2}(-x,t)=K_{1/2}(x,t)$, its adjoint kernel
$K_{1/2}^*(x,t) := K_{1/2}(x,-t)$ is the fundamental solution of
$\overline{\Theta}^{1/2} = -\partial_t + (-\Delta_x)^{1/2}$. Replacing
$K_{1/2}$ by $K_{1/2}^*$ in \eqref{eq:capacity} defines the adjoint
capacities $\overline{\gamma}_{1/2}$ and $\overline{\gamma}_{1/2,+}$.
 
We study the four capacities associated with the full family of
operators
\[
  \Theta^\alpha = \partial_t + (-\Delta_x)^\alpha, \qquad
  \overline{\Theta}^\alpha = -\partial_t + (-\Delta_x)^\alpha,
  \qquad 0 < \alpha \leq 1.
\]
We use the Fourier transform convention
$\widehat f(\xi)=\int_{\R^n}e^{-ix\cdot\xi}f(x)\dd x$.
For $s>0$, let $p_s^\alpha$ be the function on $\R^n$ whose Fourier
transform is $\xi\mapsto e^{-s|\xi|^{2\alpha}}$, and let
$K_\alpha(x,t)=p_t^\alpha(x)$ for $t>0$ and $K_\alpha(x,t)=0$ for
$t\le 0$. Then $K_\alpha$ is the fundamental solution of $\Theta^\alpha$,
$K_{1/2}$ being the kernel in \eqref{eq:K}. Its time reflection
$K_\alpha^*(x,t) = K_\alpha(x,-t)$ is the fundamental solution of
$\overline{\Theta}^\alpha$. Using these kernels in \eqref{eq:capacity}
defines $\gamma_\alpha$, $\overline{\gamma}_\alpha$, $\gamma_{\alpha,+}$
and $\overline{\gamma}_{\alpha,+}$. The endpoint $\alpha = 1$ corresponds
to the classical heat operator $\partial_t - \Delta_x$, whose fundamental
solution $K_1$ is the Gaussian kernel and whose associated capacity is the
thermal capacity studied by Watson~\cite{Watson}.
 
Apart from the Poisson case $\alpha = 1/2$ and the Gaussian case
$\alpha = 1$, no explicit formula for $K_\alpha$ is known. Its size
in the fractional range follows from the asymptotics of Blumenthal and
Getoor~\cite[Theorem~2.1]{BG} and scaling:
\begin{equation}\label{eq:Kalpha-size}
  K_\alpha(x,t) \asymp
  \frac{t}{\bigl(t^{1/\alpha} + \lvert x \rvert^2\bigr)^{(n+2\alpha)/2}},
  \qquad t > 0, \quad 0 < \alpha < 1,
\end{equation}
with constants depending only on $n$ and $\alpha$.
 
Our main result reduces the two distributional capacities to the same
extremal problem for positive measures.
 
\begin{theorem}\label{thm:half}
For every $0 < \alpha \leq 1$ and every compact set
$E \subset \R^{n+1}$,
\[
  \gamma_\alpha(E) = \gamma_{\alpha,+}(E)
  = \overline{\gamma}_{\alpha,+}(E) = \overline{\gamma}_\alpha(E).
\]
\end{theorem}

For $\alpha=1$, the equality
$\gamma_{1,+}(E)=\overline{\gamma}_{1,+}(E)$ recovers a known property
of the thermal capacity; see Brzezina~\cite[Lemma~2 and Example~2(b)]{Brzezina}.
Theorem~\ref{thm:half}
also identifies these capacities with their distributional counterparts.
 
Taking suprema over compact subsets extends these capacities and their
equality to Borel sets. The usefulness of the positive formulation is
that, since $K_\alpha \geq 0$, restricting an admissible measure to a
compact subset can only decrease its potential. This gives the following
consequence of Theorem~\ref{thm:half}.
 
\begin{corollary}\label{cor:caloric-subadditivity}
For every $0 < \alpha \leq 1$ and every sequence of Borel sets
$E_j \subset \R^{n+1}$,
\begin{equation}\label{eq:half-sa}
  \gamma_\alpha\!\left(\bigcup_{j=1}^{\infty} E_j\right)
  \leq \sum_{j=1}^{\infty} \gamma_\alpha(E_j).
\end{equation}
\end{corollary}
 
In particular, Theorem~\ref{thm:half} answers a question raised
in~\cite{MP}, namely whether $\gamma_{1/2}\approx\gamma_{1/2,+}$.
In fact, we show that the two capacities coincide. Since the compact sets that are removable for bounded
solutions of $\Theta^{1/2}$ are precisely those with
$\gamma_{1/2}(E)=0$~\cite{MP}, we obtain that $E$ is removable if and
only if $\gamma_{1/2,+}(E)=0$, or equivalently
$\overline{\gamma}_{1/2}(E)=\overline{\gamma}_{1/2,+}(E)=0$. Thus
removability is characterized by a capacity in terms of positive
measures only.
 
 The main idea of the proof of Theorem~\ref{thm:half}  is to construct equilibrium potentials on bounded open sets by means of an elementary iterative procedure involving spatial convolution and time translation. A compactness argument yields the desired equilibrium measures. We then combine a regularization and duality argument with the outer regularity of the positive capacities to establish their equality with the distributional capacities.

Hern\'andez, Mateu and Prat~\cite{HMP} proved the comparability of the
$1/2$-symmetric caloric capacity with its positive counterpart, and
its semi-additivity, using techniques from non-homogeneous harmonic
analysis, including a $Tb$ theorem. They also discussed the possibility
of an approach based on equilibrium potentials. We recover their main
comparability and semi-additivity results as a consequence of
Theorem~\ref{thm:half} and Corollary~\ref{cor:caloric-subadditivity}.

For a compact set $E\subset\R^{n+1}$, the $1/2$-symmetric caloric
capacity $\widetilde\gamma_{1/2}(E)$ is defined as in
\eqref{eq:capacity}, imposing both conditions
$\|K_{1/2}*T\|_\infty\leq 1$ and
$\|K_{1/2}^**T\|_\infty\leq 1$. Restricting to positive measures defines
$\widetilde\gamma_{1/2,+}$.
By \cite[Theorem~2.1]{HMP}, we have
\[
  \gamma_{1/2,+}(E)\approx\widetilde\gamma_{1/2,+}(E),
\]
where $\approx$ denotes comparability up to dimensional constants.
Combining this with Theorem~\ref{thm:half}, we obtain
\[
  \widetilde\gamma_{1/2,+}(E)\leq\widetilde\gamma_{1/2}(E)
  \leq\gamma_{1/2}(E)=\gamma_{1/2,+}(E)
  \lesssim\widetilde\gamma_{1/2,+}(E).
\]
In particular,
\[
  \widetilde\gamma_{1/2}(E)\approx\gamma_{1/2}(E)
  =\overline{\gamma}_{1/2}(E).
\]
Thus, requiring both potentials to be bounded, rather than just one of
them, does not change the capacity up to a multiplicative constant.
The above chain of inequalities also recovers the comparability of
$\widetilde\gamma_{1/2}$ and $\widetilde\gamma_{1/2,+}$ established in
\cite[Theorem~6.6]{HMP}. By Corollary~\ref{cor:caloric-subadditivity},
we also obtain the semi-additivity of $\widetilde\gamma_{1/2}$, recovering
\cite[Theorem~6.7]{HMP}.

After completing this work, we became aware of the results of
Nishio~\cite[Proposition~2.5 and Lemma~3.1]{Nishio} on equilibrium
potentials and the equality of the positive capacities associated with
fractional heat operators and their adjoints. Our construction follows a different approach and yields a considerably
shorter, more elementary and self-contained proof. The identification of these capacities with their
distributional counterparts is not addressed in his work.

\subsection*{Acknowledgements.}
L.P. was partially supported by MICIU (Spain) under the grant
PID2024-160507NB-I00.

\subsection*{AI disclosure}
The results of this paper and our original proofs were obtained without
the use of AI tools. We subsequently used ChatGPT to assist with language
editing, bibliographical searches, and suggestions for simplifying some
arguments and improving the exposition.

\section{Construction of equilibrium potentials}

Throughout the rest of the paper we fix $0<\alpha\le 1$ and write
$p_s=p_s^\alpha$, $K=K_\alpha$, $K^*=K_\alpha^*$,
$\overline{\Theta}=\overline{\Theta}^\alpha$, and $\gamma$,
$\overline{\gamma}$, $\gamma_+$, $\overline{\gamma}_+$ for
$\gamma_\alpha$, $\overline{\gamma}_\alpha$, $\gamma_{\alpha,+}$,
$\overline{\gamma}_{\alpha,+}$.

In this section we prove the following result.
 
\begin{theorem}\label{thm_key}
  Let $\mathcal{U}\subset \R^{n+1}$ be a bounded open set. Then there
  exists a finite Borel measure $\mu$ such that $u:= K^* * \mu$ satisfies:
  \begin{enumerate}
    \item $\supp(\mu)\subset \overline{\mathcal{U}}$.
    \item $0\leq u(\overline{x})\leq 1$ for every $\overline{x}\in \R^{n+1}$.
    \item $u\equiv 1$ $\mathcal{L}^{n+1}$-a.e.\ in $\mathcal{U}$.
    \item $\overline{\Theta} u = \mu$ in $\mathcal{D}'(\R^{n+1})$.
  \end{enumerate}
\end{theorem}
 
From now on we fix a bounded open set $\mathcal{U}\subset \R^{n+1}$.
We may assume that $\mathcal{U}$ is nonempty, since otherwise the result
is trivial.
Notice that property~4 is immediate, since $K^*$ is the fundamental
solution of the operator $\overline{\Theta}$ and $\mu$ is a finite
measure with compact support. Here $\overline{\Theta}u$ is defined by
$\langle\overline{\Theta}u,\varphi\rangle=\langle u,\Theta^\alpha\varphi\rangle$
for $\varphi\in\mathcal{C}_c^\infty(\R^{n+1})$, which is well defined since
$u\in L^\infty$ and $\Theta^\alpha\varphi\in L^1(\R^{n+1})$.
The construction of $\mu$ is guided
precisely by property~4: we know \emph{a posteriori} that it must hold,
and we will build $\mu$ so as to enforce it.
 
We first collect the properties of the kernels $p_s$ that will be used
throughout. For $r>0$ and $s>0$ we write
\[
  I_r(s):=\int_{\{|y|\ge r\}}p_s(y)\dd y .
\]
 
\begin{lemma}\label{lem:kernel}
Let $0<\alpha\le 1$ and $p_s=p_s^\alpha$. Then:
\begin{enumerate}[label=(\alph*)]
  \item For every $s>0$, $p_s\in L^1(\R^n)$, and the function
        $(x,s)\mapsto p_s(x)$ is continuous and strictly positive on
        $\R^n\times(0,\infty)$.
  \item For $s,r>0$, $p_s(-x)=p_s(x)$,
        $\int_{\R^n}p_s(x)\dd x=1$, and $p_s*p_r=p_{s+r}$.
  \item For every $r>0$, $I_r(s)\to 0$ as $s\to 0^+$.
\end{enumerate}
\end{lemma}
 
\begin{proof}
For $\alpha=1$,
\begin{equation*}
    p_s(x)=(4\pi s)^{-n/2}e^{-|x|^2/(4s)}
\end{equation*}
is explicit and all the properties can be checked directly, so let $0<\alpha<1$. Since $\xi\mapsto e^{-s|\xi|^{2\alpha}}$ is integrable, the Fourier inversion
formula
\[
  p_s(x)=(2\pi)^{-n}\int_{\R^n}e^{ix\cdot\xi}\,e^{-s|\xi|^{2\alpha}}\dd\xi
\]
holds pointwise. By the dominated convergence theorem, $(x,s)\mapsto p_s(x)$ is
continuous on $\R^n\times(0,\infty)$ and by \eqref{eq:Kalpha-size}, $p_s>0$ and $p_s\in L^1(\R^n)$, which proves (a).

Now, since the Fourier transform of $p_s$ is real and even, so is $p_s$. Moreover, $\int_{\R^n}p_s=\widehat{p_s}(0)=1$, and
$\widehat{p_s*p_r}=\widehat{p_s}\,\widehat{p_r}=\widehat{p_{s+r}}$ which yields
$p_s*p_r=p_{s+r}$. This proves (b).

Notice that the change of variables
$\xi\mapsto s^{-1/(2\alpha)}\xi$ gives the scaling
\begin{equation}\label{eq:scaling}
  p_s(x)=s^{-n/(2\alpha)}\,p_1\bigl(s^{-1/(2\alpha)}x\bigr).
\end{equation}
Hence, since $p_1\in L^1(\R^n)$,
\[
  I_r(s)=\int_{\{|z|\ge r s^{-1/(2\alpha)}\}}p_1(z)\dd z\xrightarrow[s\to0^+]{}0,
\]
which gives $(c)$.

\end{proof}
 
Observe that by Lemma \ref{lem:kernel}, $K,K^*\in L^1_{\mathrm{loc}}(\R^{n+1})$ and $K$ and $K^*$ are lower semicontinuous on
$\R^{n+1}$, since $K$ is nonnegative, continuous for $t>0$, and vanishes
for $t\le0$.

\begin{definition}
  Let $f\colon \R^{n+1}\longrightarrow [0,+\infty)$ be a Borel function.
  For every $s>0$ we define
  \begin{equation*}
    Q_sf(x,t) := \int_{\R^n} p_s(x-y)f(y,t+s)\dd y.
  \end{equation*}
  The integral takes values in $[0,+\infty]$.
\end{definition}
 
The same formula defines $Q_sf$ for every bounded Borel function $f$. On
this class of functions $Q_s$ is linear and positive, and by
Lemma~\ref{lem:kernel} it satisfies $Q_s1 = 1$. In particular,
$0\leq f\leq 1$ implies $0\leq Q_sf\leq 1$ pointwise. Moreover, since
$p_s*p_r = p_{s+r}$ for $s,r>0$,
\begin{equation}\label{eq:composition}
  Q_s Q_r f = Q_{s+r} f, \qquad s,r>0.
\end{equation}
 
The operator $Q_s$ is closely related to $\overline{\Theta}$, as the
following lemma shows.
 
\begin{lemma}\label{lem:generator}
  Let $\varphi\in \mathcal{C}^\infty_c(\R^{n+1})$. Then
  \begin{equation*}
    \lim_{h\to 0^+} \frac{\varphi- Q_h \varphi}{h} = \overline{\Theta}\varphi
  \end{equation*}
  uniformly in $\overline{x}\in\R^{n+1}$.
\end{lemma}
 
\begin{proof}
By the definition of $Q_h$,
\begin{equation*}
  \frac{\varphi(x,t)-Q_h\varphi(x,t)}{h}
  =\frac{\varphi(x,t)-(p_h*\varphi(\cdot,t))(x)}{h}
  -\int_{\R^n}p_h(x-y)
    \frac{\varphi(y,t+h)-\varphi(y,t)}{h}\dd y.
\end{equation*}
By Fourier inversion and the dominated convergence theorem, the first
term converges uniformly to $(-\Delta_x)^\alpha\varphi$, since
$(1-e^{-h|\xi|^{2\alpha}})/h\le |\xi|^{2\alpha}$ and the spatial Fourier
transforms of $\varphi(\cdot,t)$ are rapidly decreasing uniformly in $t$.
See also \cite[Theorem~1.1(h)]{Kwasnicki} for the fractional case.
By Lemma~\ref{lem:kernel}(b),(c), $(p_h)_{h>0}$ is an approximation of the
identity. Since the time difference quotient converges uniformly to
$\partial_t\varphi$, which is uniformly continuous, the second term
converges uniformly to $-\partial_t\varphi$.
This proves the lemma.
\end{proof}

This identity motivates the construction below, in which the difference
quotient $(w_h-Q_hw_h)/h$ plays the role of a discrete analogue of
$\overline{\Theta}w_h$.
 
\begin{lemma}\label{lem:wh}
  For every $h>0$ there exists a Borel function
  $w_h \colon \R^{n+1}\longrightarrow [0,1]$ such that
  \begin{equation*}
    w_h = \chi_{\mathcal{U}} + (1-\chi_{\mathcal{U}})Q_h w_h.
  \end{equation*}
\end{lemma}
 
\begin{proof}
  For every bounded nonnegative Borel function $f$ we set
  \[
    B_h f = (1-\chi_{\mathcal{U}})Q_h f,
  \]
  and for $k\geq0$ define
  \[
    w_h^{(k)}:=\sum_{i=0}^k B_h^i\chi_{\mathcal{U}}
    =1-B_h^{k+1}1,
  \]
  where the last equality follows from
  $\chi_{\mathcal{U}}=(\mathrm{Id}-B_h)1$. By positivity of $B_h$,
  \[
    0\leq w_h^{(k)}\leq w_h^{(k+1)}\leq1.
  \]
  Thus $w_h:=\lim_{k\to+\infty}w_h^{(k)}$ is a Borel function with
  $0\leq w_h\leq1$. Since
  $w_h^{(k+1)}=\chi_{\mathcal{U}}+B_hw_h^{(k)}$, the monotone convergence
  theorem yields
  \[
    w_h=\chi_{\mathcal{U}}+B_hw_h
       =\chi_{\mathcal{U}}+(1-\chi_{\mathcal{U}})Q_hw_h,
  \]
  as desired.
\end{proof}
 
For every $h>0$, the function $w_h$ satisfies
\begin{equation*}
  \frac{w_h(\overline{x})-Q_hw_h(\overline{x})}{h}=
  \begin{cases}
    \dfrac{1-Q_hw_h(\overline{x})}{h}\ge 0 & \overline{x}\in\mathcal{U}\\[2mm]
    0 & \overline{x}\notin\mathcal{U}
  \end{cases}.
\end{equation*}
Indeed, by Lemma~\ref{lem:wh} we have $w_h = 1$ in $\mathcal{U}$ and
$w_h = Q_hw_h$ in $\mathcal{U}^c$, while $Q_h w_h\leq Q_h1= 1$
everywhere.
 
We define
\begin{equation*}
  t_{\mathrm{top}}:= \sup\pi(\mathcal{U}),
\end{equation*}
where $\pi\colon \R^n \times \R \longrightarrow \R$, $\pi(x,t) = t$, is
the projection onto the time axis. Since $\mathcal{U}$ is bounded,
$t_{\mathrm{top}}<\infty$.
 
\begin{lemma}\label{t_top_lemma}
  For every $h>0$, if $t\geq t_{\mathrm{top}}$, then $w_h(x,t) = 0$
  for every $x\in \R^n$.
\end{lemma}
 
\begin{proof}
  We show by induction on $k$ that $w_h^{(k)}(x,t)=0$ for every
  $x\in\R^n$ and every $t\geq t_{\mathrm{top}}$; the claim then follows
  by letting $k\to +\infty$. Since $\mathcal{U}$ is open, no point
  $(x,t)$ with $t\geq t_{\mathrm{top}}$ belongs to $\mathcal{U}$, that
  is, $\chi_{\mathcal{U}}(x,t) = 0$. In particular, the claim holds for
  $w_h^{(0)}=\chi_{\mathcal{U}}$.
 
  Fix $k\geq 0$, assume that the claim holds for $w_h^{(k)}$, and let
  $t\geq t_{\mathrm{top}}$. Then, for every $x\in \R^n$,
  \begin{equation*}
    w_h^{(k+1)}(x,t) = Q_h w_h^{(k)}(x,t)
    = \int_{\R^n} p_h(x-y)\,w_h^{(k)}(y,t+h)\dd y = 0,
  \end{equation*}
  where the last equality follows from the induction hypothesis, since
  $t+h\geq t_{\mathrm{top}}$.
\end{proof}
 
\begin{definition}
  For each $h>0$ we define
  \begin{equation*}
    \varphi_h := \frac{w_h-Q_hw_h}{h}\geq 0,\qquad
    d\mu_h := \varphi_h\dd\mathcal{L}^{n+1},\qquad
    u_h := K^* * \mu_h.
  \end{equation*}
\end{definition}
 
We now prove the key lemma of this section.
 
\begin{lemma}\label{lem:key}
  For each $h>0$ the following hold:
  \begin{enumerate}
    \item $\supp(\mu_h) \subset \overline{\mathcal{U}}$.
    \item $u_h(\overline{x}) = \dfrac{1}{h}\displaystyle\int_0^h Q_s w_h (\overline{x})\dd s$
          for every $\overline{x}\in\R^{n+1}$.
    \item $0\leq u_h\leq 1$.
    \item There exists $C_{\mathcal{U}}>0$, independent of $h$, such that
          $\mu_h(\R^{n+1})\leq C_{\mathcal{U}}^{-1}$.
    \item $\displaystyle\lim_{h\to 0^+}u_h(\overline{x}) = 1$ for every
          $\overline{x}\in \mathcal{U}$.
  \end{enumerate}
\end{lemma}
 
\begin{proof}
  1. This follows from the fact that $\varphi_h = 0$ in $\mathcal{U}^c$.
 
  2. We first observe that, for every Borel function $f\geq 0$,
  \begin{equation*}
    (K^* * f)(\overline{x}) = \int_0^\infty Q_s f(\overline{x})\dd s.
  \end{equation*}
  Indeed, writing $\overline{x}=(x,t)$ and $\overline{y}=(y,\tau)$, we have
  $K^*(\overline{x}-\overline{y})=p_{\tau-t}(x-y)$ if $\tau>t$ and
  $K^*(\overline{x}-\overline{y})=0$ otherwise. Hence, by Tonelli's
  theorem and the change of variables $r = \tau-t$,
  \begin{align*}
    (K^**f)(\overline{x})
    &= \int_{\R^{n+1}} K^*(\overline{x}-\overline{y})f(\overline{y})\dd\mathcal{L}^{n+1}(\overline{y})
     = \int_{t}^{\infty}\int_{\R^n} p_{\tau-t}(x-y)f(y,\tau)\dd y\dd\tau\\
    &= \int_{0}^\infty \int_{\R^n} p_r(x-y)f(y,t+r)\dd y\dd r
     = \int_0^\infty Q_rf(\overline{x})\dd r.
  \end{align*}
  We now apply this identity to $f=\varphi_h$. Since $0\leq w_h\leq1$
  and $Q_sw_h(x,t)=0$ whenever $t+s\geq t_{\mathrm{top}}$ by
  Lemma~\ref{t_top_lemma}, all the following integrals are finite.
  By \eqref{eq:composition},
  \begin{equation*}
    u_h(\overline{x})=\int_0^\infty Q_s\varphi_h(\overline{x})\dd s
    =\frac1h\int_0^\infty (Q_sw_h-Q_{s+h}w_h)(\overline{x})\dd s
    =\frac1h\int_0^h Q_sw_h(\overline{x})\dd s.
  \end{equation*}

  3. By 2 and $0\leq Q_sw_h\leq1$, we have
  \[
    0\leq u_h(\overline{x})=\frac1h\int_0^h Q_sw_h(\overline{x})\dd s\leq1.
  \]

  4. Fix $x_0\in\R^n$ and take
  $t_0<\inf_{(x,t)\in\overline{\mathcal{U}}}t$. Write
  $\overline{x}_0=(x_0,t_0)$. Since $\tau-t_0$ is bounded below by a
  positive constant for $(y,\tau)\in\overline{\mathcal{U}}$,
  Lemma~\ref{lem:kernel}(a) shows that $K^*(\overline{x}_0-\cdot\,)$ is
  continuous and strictly positive on the compact set
  $\overline{\mathcal{U}}$. Thus it attains a minimum
  $C_{\mathcal{U}}>0$, which does not depend on $h$. Hence, by 1 and 3,
  \begin{equation*}
    1\geq u_h(\overline{x}_0)
    = \int_{\overline{\mathcal{U}}} K^*(\overline{x}_0-\overline{y})\dd\mu_h(\overline{y})
    \geq C_\mathcal{U}\,\mu_h(\R^{n+1}),
  \end{equation*}
  which gives the result.
 
  5. Fix $\overline{x}=(x,t)\in \mathcal{U}$. Since
  $w_h\geq \chi_{\mathcal{U}}$ and $Q_s$ is positive,
  \begin{equation*}
    1\geq u_h(\overline{x}) \geq \frac{1}{h}\int_0^h Q_s \chi_{\mathcal{U}}(\overline{x})\dd s.
  \end{equation*}
  Hence it suffices to check that
  \begin{equation*}
    \lim_{h\to 0^+}\frac{1}{h}\int_{0}^h Q_s \chi_{\mathcal{U}}(\overline{x})\dd s=1.
  \end{equation*}
  Let $d:= \dist(\overline{x},\mathcal{U}^c)>0$. If $0<s<d/2$ and
  $|y|<d/2$, then $(x-y,t+s)\in \mathcal{U}$. Consequently, by
  Lemma~\ref{lem:kernel}(b), for $0<s<d/2$,
  \begin{equation*}
    0\leq 1-Q_s \chi_{\mathcal{U}}(x,t)
    = \int_{\R^n}p_s(y)\bigl[1-\chi_{\mathcal{U}}(x-y,t+s)\bigr]\dd y
    \leq \int_{\{|y|\geq d/2\}}p_s(y)\dd y = I_{d/2}(s).
  \end{equation*}
  Hence, for $0<h<d/2$,
  \begin{equation*}
    0\leq 1-u_h(\overline{x})
    \leq \frac{1}{h}\int_0^h \bigl[1-Q_s\chi_{\mathcal{U}}(\overline{x})\bigr]\dd s
    \leq \sup_{0<s<h}I_{d/2}(s)\xrightarrow[h\to 0^+]{} 0,
  \end{equation*}
  by Lemma~\ref{lem:kernel}(c).
\end{proof}
 
Using Lemma~\ref{lem:key}, we are now ready to prove
Theorem~\ref{thm_key}.
 
\begin{proof}[Proof of Theorem~\ref{thm_key}]
By Lemma~\ref{lem:key}(4) we have
\begin{equation*}
  \sup_{h>0}\norm{\mu_h}\leq C_\mathcal{U}^{-1}.
\end{equation*}
By \cite[Theorem~1.23]{Mattila}, we can extract a sequence
$h_j\searrow 0$ and a finite Borel measure $\mu$ such that
$\mu_{h_j}\xrightharpoonup{*} \mu$. Since every $\mu_{h_j}$ is supported
on $\overline{\mathcal{U}}$, so is $\mu$. For the same reason,
\begin{equation}\label{eq:weakC}
  \lim_{j\to +\infty}\int_{\R^{n+1}}g\dd\mu_{h_j} = \int_{\R^{n+1}}g\dd\mu
  \qquad\text{for every } g\in\mathcal{C}(\R^{n+1}),
\end{equation}
as one sees by replacing $g$ by $\chi g$, where
$\chi\in \mathcal{C}_c(\R^{n+1})$ equals $1$ on $\overline{\mathcal{U}}$.
We also define $u:=K^**\mu$, that is, the potential of the measure $\mu$
with respect to the kernel $K^*$.
 
We now prove that $0\leq u(\overline{x})\leq 1$ for every
$\overline{x}\in \R^{n+1}$. Notice that this shows that $\mu$ is
admissible for $\overline{\gamma}_+(\overline{\mathcal{U}})$, and
therefore $\mu(\overline{\mathcal{U}})\leq
\overline{\gamma}_+(\overline{\mathcal{U}})$. The lower bound is clear.
For the upper bound, fix $\overline{x}\in \R^{n+1}$. The function
$K^*(\overline{x}-\cdot\,)$ is nonnegative and lower semicontinuous, so
there exists a sequence $(f_i)_{i\geq 1}\subset \mathcal{C}_c(\R^{n+1})$
with $0\le f_i \nearrow K^*(\overline{x}-\cdot\,)$. Then, for every
$i\geq 1$,
\begin{equation*}
  \int_{\R^{n+1}} f_i\dd\mu
  = \lim_{j\to +\infty}\int_{\R^{n+1}} f_i\dd\mu_{h_j}
  \leq \liminf_{j\to +\infty}\int_{\R^{n+1}} K^*(\overline{x}-\overline{y})\dd\mu_{h_j}(\overline{y})
  = \liminf_{j\to +\infty}u_{h_j}(\overline{x})\leq 1.
\end{equation*}
Thus, by monotone convergence,
\begin{equation*}
  u(\overline{x}) = \lim_{i\to +\infty} \int_{\R^{n+1}} f_i\dd\mu \leq 1,
\end{equation*}
as desired.
 
Finally, we prove that $u\equiv 1$ $\mathcal{L}^{n+1}$-a.e.\ in
$\mathcal{U}$. We first check that $u_{h_j}\to u$ in
$\mathcal{D}'(\R^{n+1})$. Fix $\varphi\in \mathcal{C}_c^\infty(\R^{n+1})$.
Since $K\in L^1_{\mathrm{loc}}(\R^{n+1})$, the function $K*\varphi$ is
continuous, and since $\int_{\R^n}K(x,t)\dd x = 1$ for $t>0$, the
function $K*|\varphi|$ is bounded; this justifies the use of Fubini's
theorem below. Using \eqref{eq:weakC} with $g = K*\varphi$, we obtain
\begin{equation*}
  \langle u_{h_j},\varphi\rangle
  =\int_{\R^{n+1}}(K*\varphi)\dd\mu_{h_j}
  \xrightarrow[j\to+\infty]{}\int_{\R^{n+1}}(K*\varphi)\dd\mu
   =\langle u,\varphi\rangle.
\end{equation*}
 
Now fix $\varphi\in \mathcal{C}^\infty_c(\mathcal{U})$. Since
$u_{h_j}\to 1$ pointwise in $\mathcal{U}$ and
$|u_{h_j}\varphi|\leq |\varphi|$, the dominated convergence theorem gives
\begin{equation*}
  \lim_{j\to +\infty} \int_{\mathcal{U}}u_{h_j}(\overline{x})\,\varphi(\overline{x})\dd\mathcal{L}^{n+1}(\overline{x})
  = \int_{\mathcal{U}}\varphi(\overline{x})\dd\mathcal{L}^{n+1}(\overline{x}).
\end{equation*}
On the other hand, since $\supp(\varphi)\subset \mathcal{U}$, the
convergence $u_{h_j}\to u$ in $\mathcal{D}'(\R^{n+1})$ yields
\begin{equation*}
  \lim_{j\to +\infty}\int_{\mathcal{U}} u_{h_j}(\overline{x})\,\varphi(\overline{x})\dd\mathcal{L}^{n+1}(\overline{x})
  = \int_{\mathcal{U}} u(\overline{x})\,\varphi(\overline{x})\dd\mathcal{L}^{n+1}(\overline{x}).
\end{equation*}
Hence $\int_{\mathcal{U}}(u-1)\,\varphi\dd\mathcal{L}^{n+1}=0$ for every
$\varphi\in\mathcal{C}^\infty_c(\mathcal{U})$, and since $u\in L^\infty$,
we conclude that $u=1$ $\mathcal{L}^{n+1}$-a.e.\ in $\mathcal{U}$.
\end{proof}
 
\section{Proof of the main results}
 
We first need the outer regularity of the positive capacities. For
$\alpha=1/2$ it was proved in~\cite{Hernandez}; we include the argument
for every $0<\alpha\le1$. For $r>0$ and a compact set $E\subset\R^{n+1}$
we write
$\mathcal{U}_r(E):=\{\overline{x}\in \R^{n+1} : \dist(\overline{x},E)<r\}$.
 
\begin{lemma}\label{lem:outer}
Let $E\subset\R^{n+1}$ be compact. Then
\[
  \overline{\gamma}_+(E)=\lim_{k\to+\infty}\overline{\gamma}_+\bigl(\overline{\mathcal{U}_{1/k}(E)}\bigr),
\]
and the same holds for $\gamma_+$.
\end{lemma}
 
\begin{proof}
We may assume that $E\ne\varnothing$. Write $E_k:=\overline{\mathcal{U}_{1/k}(E)}$, a decreasing sequence of
compact sets with $\bigcap_kE_k=E$. By monotonicity,
$\overline{\gamma}_+(E_k)$ is nonincreasing and bounded below by
$\overline{\gamma}_+(E)$, so it suffices to show that
$\lim_k\overline{\gamma}_+(E_k)\le\overline{\gamma}_+(E)$.
 
We first note that if $\nu$ is a positive measure with
$\norm{K^**\nu}_\infty\le1$, then $K^**\nu\le1$ everywhere. Indeed,
$K^**\nu$ is lower semicontinuous by Fatou's lemma, since $K^*$ is, so the
set $\{K^**\nu>1\}$ is open and $\mathcal{L}^{n+1}$-null, hence empty.
 
For each $k$, let $\nu_k$ be admissible for $\overline{\gamma}_+(E_k)$
with $\nu_k(E_k)\ge\overline{\gamma}_+(E_k)-1/k$. Choosing
$\overline{x}_0$ below $E_1$ as in the proof of
Lemma~\ref{lem:key}(4), we get
$\sup_{k\geq 1}\nu_k(\R^{n+1})\le C_{E_1}^{-1}<\infty$. As in the proof of
Theorem~\ref{thm_key}, there are a subsequence (not relabelled) and a
finite Borel measure $\nu$ with $\nu_k\xrightharpoonup{*}\nu$. Since
$\supp(\nu_k)\subset E_k\subset E_m$ for $k\ge m$, we get
$\supp(\nu)\subset\bigcap_mE_m=E$. Moreover, the argument used there with
$f_i\nearrow K^*(\overline{x}-\cdot\,)$, together with the previous
observation, shows that $K^**\nu\le1$ everywhere, so $\nu$ is admissible
for $\overline{\gamma}_+(E)$. Finally, testing the weak-$*$ convergence
against $\chi\in\mathcal{C}_c(\R^{n+1})$ with $\chi=1$ on $E_1$,
\[
  \overline{\gamma}_+(E)\ge\nu(E)=\lim_{k\to+\infty}\nu_k(E_1)
  \ge\lim_{k\to+\infty}\Bigl(\overline{\gamma}_+(E_k)-\frac1k\Bigr).
\]
The case of $\gamma_+$ follows in the same way, interchanging the roles
of $K$ and $K^*$.
\end{proof}
 
Using Theorem~\ref{thm_key} and Lemma~\ref{lem:outer}, we can now prove
the main results of this article.
 
\begin{proof}[Proof of Theorem~\ref{thm:half}]
Fix a nonempty compact set $E\subset \R^{n+1}$, since the case $E=\varnothing$ is trivial. We shall prove that
$\gamma(E)\leq \overline{\gamma}_+(E)$; reversing time in the previous
arguments (that is, interchanging the roles of $K^*$ and $K$), one
obtains in the same way that $\overline{\gamma}(E)\leq \gamma_+(E)$.
Since restricting the supremum to positive measures can only decrease the
capacity, we also have $\gamma_+\leq \gamma$ and
$\overline{\gamma}_+\leq \overline{\gamma}$, and therefore
\begin{equation*}
  \gamma(E)\leq \overline{\gamma}_+(E)\leq \overline{\gamma}(E)\leq \gamma_+(E)\leq \gamma(E),
\end{equation*}
so that all four capacities coincide.
 
Let $T$ be an admissible distribution for $\gamma(E)$. Fix a bounded
open set $\mathcal{U}\subset \R^{n+1}$ with $E\subset \mathcal{U}$, and
let $\mu$ and $u$ be given by Theorem~\ref{thm_key}. Fix $\delta>0$ small
enough so that $\mathcal{U}_{2\delta}(E)\subset \mathcal{U}$, and
$\rho_\delta \in \mathcal{C}^\infty_c(\R^{n+1})$ with
$\rho_\delta \geq 0$, $\supp(\rho_\delta)\subset B(0,\delta)$ and
$\int_{\R^{n+1}} \rho_\delta\dd\mathcal{L}^{n+1}= 1$. Since $u\equiv 1$
$\mathcal{L}^{n+1}$-a.e.\ in $\mathcal{U}$, for every
$\overline{x}\in \mathcal{U}_{\delta}(E)$ we have
\begin{equation*}
  (u*\rho_\delta)(\overline{x})
  = \int_{\R^{n+1}} u(\overline{x}-\overline{y})\,\rho_{\delta}(\overline{y})\dd\mathcal{L}^{n+1}(\overline{y}) = 1,
\end{equation*}
because $\overline{x}-\overline{y}\in \mathcal{U}_{2\delta}(E)\subset \mathcal{U}$
whenever $\overline{y}\in \supp(\rho_\delta)$. Thus $u*\rho_\delta$ is a
smooth function equal to $1$ in an open neighbourhood of
$E\supseteq \supp(T)$, so that
$\langle T,1\rangle = \langle T,u*\rho_\delta\rangle$. Moreover,
$\rho_\delta * \mu \in \mathcal{C}_c^\infty(\R^{n+1})$ is nonnegative
and, by Fubini's theorem, $u*\rho_\delta = K^**(\rho_\delta * \mu)$.
Therefore, using that
$\langle T,K^**g\rangle=\langle K*T,g\rangle$ for
$g\in\mathcal{C}^\infty_c(\R^{n+1})$ and that $\norm{K*T}_\infty\leq 1$,
\begin{align*}
  |\langle T,1\rangle|
  &= |\langle T,u*\rho_\delta\rangle|
   = |\langle T, K^**(\rho_\delta*\mu)\rangle|
   = |\langle K*T, \rho_\delta*\mu\rangle|
   \leq \int_{\R^{n+1}}(\rho_\delta*\mu)\dd\mathcal{L}^{n+1}\\
  &=\int_{\R^{n+1}}\!\int_{\R^{n+1}} \rho_\delta(\overline{x}-\overline{y})\dd\mu(\overline{y})\dd\mathcal{L}^{n+1}(\overline{x})
   =\int_{\R^{n+1}}\!\int_{\R^{n+1}}\rho_\delta(\overline{x}-\overline{y})\dd\mathcal{L}^{n+1}(\overline{x})\dd\mu(\overline{y})\\
  &= \mu(\overline{\mathcal{U}})\leq \overline{\gamma}_+(\overline{\mathcal{U}}).
\end{align*}
Since $T$ is arbitrary, $\gamma(E)\leq \overline{\gamma}_+(\overline{\mathcal{U}})$.
Taking $\mathcal{U}=\mathcal{U}_{1/k}(E)$ and letting $k\to+\infty$,
Lemma~\ref{lem:outer} gives $\gamma(E)\le\overline{\gamma}_+(E)$, which
concludes the proof.
\end{proof}
 
Finally, we prove Corollary~\ref{cor:caloric-subadditivity}.
 
\begin{proof}[Proof of Corollary~\ref{cor:caloric-subadditivity}]
  By Theorem~\ref{thm:half}, it suffices to prove that, for every sequence
  $(E_j)_{j\geq 1}$ of Borel sets in $\R^{n+1}$,
  \begin{equation*}
    \gamma_+\biggl(\bigcup_{j=1}^{\infty}E_j\biggr)\leq \sum_{j=1}^\infty \gamma_+(E_j).
  \end{equation*}
  Let $F\subset \bigcup_{j=1}^\infty E_j$ be a compact set, let $\mu$ be
  an admissible measure for $\gamma_+(F)$, and consider
  \begin{equation*}
    A_1:=F\cap E_1,\qquad
    A_j:= (F\cap E_j)\setminus \bigcup_{i=1}^{j-1}E_i,\quad j\geq 2.
  \end{equation*}
  The sets $A_j$ are pairwise disjoint Borel sets and
  $F= \bigcup_{j=1}^\infty A_j$.
 
  Fix $j\geq 1$ and a compact set $D\subset A_j$. We denote by
  $\mu\llcorner D$ the restriction of $\mu$ to $D$. Since $K\geq 0$,
  \begin{equation*}
    0\leq K*(\mu\llcorner D)\leq K*\mu \leq 1\quad \mathcal{L}^{n+1}\text{-a.e.}
  \end{equation*}
  Hence $\mu\llcorner D$ is admissible for $\gamma_+(D)$, and
  \begin{equation*}
    \mu(D)\leq \gamma_+(D)\leq \gamma_+(E_j),
  \end{equation*}
  where the last inequality holds because $D\subset E_j$. Since $\mu$ is
  a finite Radon measure, it is inner regular on Borel sets, and therefore
  $\mu(A_j)\leq \gamma_+(E_j)$. Summing over $j$,
  \begin{equation*}
    \mu(F) =\sum_{j=1}^\infty \mu(A_j)\leq \sum_{j=1}^\infty \gamma_+(E_j).
  \end{equation*}
  Taking the supremum over all admissible measures for $\gamma_+(F)$, and
  then over all compact sets $F\subset \bigcup_{j=1}^\infty E_j$, we
  obtain the desired inequality
  \begin{equation*}
    \gamma_+\biggl(\bigcup_{j=1}^\infty E_j\biggr)\leq \sum_{j=1}^{\infty}\gamma_+(E_j). \qedhere
  \end{equation*}
\end{proof}

\end{document}